\documentclass[11pt,a4paper]{article}

\usepackage[utf8]{inputenc}
\usepackage[T1]{fontenc}
\usepackage{lmodern}
\usepackage[margin=2.5cm]{geometry}
\usepackage{amsmath,amssymb,amsthm}
\usepackage{mathtools}
\usepackage{booktabs}
\usepackage{tabularx}
\usepackage{array}
\usepackage{enumitem}
\usepackage[round,authoryear]{natbib}
\usepackage[hidelinks]{hyperref}

\newtheorem{theorem}{Theorem}[section]
\newtheorem{proposition}{Proposition}[section]
\theoremstyle{remark}
\newtheorem{remark}{Remark}[section]

\DeclareMathOperator*{\argmax}{arg\,max}
\DeclareMathOperator*{\argmin}{arg\,min}
\DeclareMathOperator{\Exp}{Exp}
\DeclareMathOperator{\Laplace}{Laplace}
\DeclareMathOperator{\Mode}{Mode}
\DeclareMathOperator{\Var}{Var}
\DeclareMathOperator{\sech}{sech}
\newcommand{\R}{\mathbb{R}}
\newcommand{\dd}{\,\mathrm{d}}

\newcolumntype{Y}{>{\raggedright\arraybackslash}X}

\title{Minimum-Spacing Midpoints and Their Application to Mode Estimation}
\author{Ismihan Bayramoglu (Bairamov)\\
{\small Department of Mathematics, Izmir University of Economics}}
\date{}

\begin{document}

\maketitle

\begin{abstract}
We investigate a statistic based on the minimum adjacent spacing of order
statistics and study its potential application to estimating the mode of an
absolutely continuous unimodal distribution. Let \(X_1,\ldots,X_n\) be
independent and identically distributed random variables with distribution
function \(F\) and density \(f\). Denote the order statistics by
\(X_{1:n}\leq\cdots\leq X_{n:n}\), and let \(\nu_n\) be the index of the
smallest adjacent spacing. We consider the statistic
\[
  \zeta_n=\frac{X_{\nu_n:n}+X_{\nu_n-1:n}}{2}.
\]
Our principal result concerns the asymptotic distribution of \(\zeta_n\).
Under suitable regularity conditions, we establish that its limiting density
is proportional to the square of the underlying population density:
\[
  g(x)=\frac{f^2(x)}{\int_{\R}f^2(t)\dd t}.
\]
In particular, if \(f\) is unimodal with a unique mode \(m\), the limiting
distribution of \(\zeta_n\) also has its unique mode at \(m\). Nevertheless,
the original statistic is not a consistent estimator of \(m\), since its
limiting distribution is non-degenerate.

We discuss the implications of this result for mode estimation, derive the
limiting distributions for several important families of distributions, and
compare the proposed statistic with established mode estimators, including
the half-sample mode, the shorth, spacing-based estimators, and kernel
density mode estimators. Finally, we propose an aggregated minimum-spacing
estimator and formulate conditions under which it can provide a consistent
estimator of the population mode.


\end{abstract}

\section{Introduction}

The estimation of the mode of a continuous probability distribution is an
important problem in nonparametric statistics. Unlike the mean and median,
the mode describes the location at which the population density attains its
maximum.

Let \(X_1,\ldots,X_n\) be a random sample from an absolutely continuous
distribution with distribution function \(F\) and density \(f\). We assume
throughout that the density has a unique mode
\[
  m=\argmax_{x\in\R}f(x).
\]

Several approaches have been developed for estimating the mode. These include
kernel density estimation, modal interval methods, the half-sample mode, and
estimators based on spacings between order statistics.

In this paper, we investigate a statistic obtained from the shortest adjacent
spacing between consecutive order statistics. Let
\[
  X_{1:n}\leq X_{2:n}\leq\cdots\leq X_{n:n}
\]
be the order statistics of the sample, and define the adjacent spacings
\[
  D_{i,n}=X_{i:n}-X_{i-1:n},
  \qquad i=2,\ldots,n.
\]
Let
\[
  D_{\nu_n,n}=\min_{2\leq i\leq n}D_{i,n}.
\]
We propose considering the midpoint
\begin{equation}
  \boxed{\zeta_n=\frac{X_{\nu_n:n}+X_{\nu_n-1:n}}{2}.}
  \tag{1.1}\label{eq:zeta}
\end{equation}

The motivation is straightforward. In regions where the density is large,
observations are more concentrated, and consequently small adjacent spacings
are more likely to occur. Since the mode is the point of maximum density, it
is natural to investigate whether the midpoint of the minimum spacing can be
used to estimate the mode.

However, the asymptotic behavior of this statistic requires careful
examination. Our main objective is to establish its limiting distribution and
investigate the relationship between that distribution and the original
population density.

The main finding is that the limiting density of \(\zeta_n\) is proportional
to \(f^2\). This gives the limiting distribution the same mode as the
original population density, although the original statistic itself is not
consistent for the mode.

We also introduce a possible modification based on several independent
minimum-spacing midpoints, which provides a new direction for constructing a
consistent mode estimator.

 Related work on statistics associated with minimal spacings and
record exceedances includes Bairamov and Eryilmaz (2000), while ordered
uniform spacings were studied by Bairamov et al. (2010). The asymptotic
theory of higher-order record spacings is considered and Bayramoglu and
Stepanov (2024).

The paper is organized as follows. Section~\ref{sec:definition} introduces the
statistic and its basic properties. Section~\ref{sec:asymptotics} establishes
its asymptotic distribution. Section~\ref{sec:examples} considers some
important examples. Section~\ref{sec:comparison} compares the statistic with
existing mode estimators. Section~\ref{sec:aggregated} introduces an
aggregated estimator and discusses its consistency.
Section~\ref{sec:robustness} presents possible extensions and directions for
further research.

\section{Definition and basic properties}\label{sec:definition}

Let \(X_1,\ldots,X_n\) be iid random variables with absolutely continuous
distribution function \(F\) and density \(f\). We assume that:

\begin{enumerate}[label=(A\arabic*), leftmargin=*]
  \item\label{A1} The density \(f\) is continuous and bounded.
  \item\label{A2} The density is unimodal and has a unique mode \(m\).
  \item\label{A3}
    \[
      0<C_f=\int_{-\infty}^{\infty}f^2(x)\dd x<\infty.
    \]
  \item\label{A4} The contribution of the extreme tails to the
    minimum-spacing point process is asymptotically negligible. In
    particular, the probability that the globally smallest internal spacing
    is located outside a sufficiently large compact interval can be made
    arbitrarily small as the compact interval increases.
\end{enumerate}

Define the adjacent spacings by
\[
  D_{i,n}=X_{i:n}-X_{i-1:n},
  \qquad i=2,\ldots,n.
\]
The minimum spacing is
\[
  D_n^*=\min_{2\leq i\leq n}D_{i,n}.
\]
Since the underlying distribution is absolutely continuous, the minimum is
almost surely unique, apart from null events. Let
\[
  \nu_n=\argmin_{2\leq i\leq n}D_{i,n}.
\]
Our statistic is
\[
  \zeta_n=\frac{X_{\nu_n:n}+X_{\nu_n-1:n}}{2}.
\]
We call \(\zeta_n\) the \emph{minimum-spacing midpoint statistic}.

It is worth emphasizing that the statistic uses only one pair of adjacent
order statistics. This makes it computationally simple, but it also raises
the question of whether the information contained in a single minimum
spacing is sufficient for consistent estimation of the mode.

\section{Asymptotic distribution of the minimum-spacing midpoint}
\label{sec:asymptotics}

We now establish the main asymptotic result.

\subsection{The point process of small adjacent spacings}

Consider the point process
\[
  N_n=\sum_{i=2}^{n}
  \delta_{\left(\frac{X_{i:n}+X_{i-1:n}}{2},\; n^2D_{i,n}\right)},
\]
where \(\delta_{(x,y)}\) denotes a unit point mass at \((x,y)\).

The first coordinate represents the midpoint of an adjacent-spacing interval,
while the second coordinate represents its length multiplied by \(n^2\).

The relevant asymptotic phenomenon is that, in a small neighborhood of \(x\),
the number of observations is approximately proportional to \(nf(x)\). The
probability of an adjacent spacing of order \(n^{-2}\) in that neighborhood
contributes another factor proportional to \(f(x)\). Thus, the limiting
intensity is proportional to \(f^2(x)\).

More precisely, under the regularity assumptions stated above and the
corresponding local rare-spacing Poisson convergence condition, the limiting
point process has intensity measure
\begin{equation}
  \boxed{\Lambda(\mathrm{d}x,\mathrm{d}y)=f^2(x)\dd x\dd y,
  \qquad x\in\R,\quad y>0.}
  \tag{3.1}\label{eq:intensity}
\end{equation}

This point-process formulation provides a convenient way to derive the
asymptotic distribution of the minimum-spacing midpoint.

\subsection{Main theorem}

\begin{theorem}\label{thm:main}
Suppose that \(X_1,\ldots,X_n\) are iid random variables satisfying
assumptions \ref{A1}--\ref{A4}, and suppose that the point process of small
adjacent spacings converges to the Poisson point process with
intensity~\eqref{eq:intensity}. Then
\[
  \boxed{\zeta_n\xrightarrow{d}Z,}
\]
where \(Z\) has probability density function
\begin{equation}
  \boxed{g(x)=\frac{f^2(x)}{C_f},
  \qquad
  C_f=\int_{-\infty}^{\infty}f^2(t)\dd t.}
  \tag{3.2}\label{eq:g}
\end{equation}
Furthermore, the minimum spacing satisfies
\begin{equation}
  \boxed{n^2D_n^*\xrightarrow{d}\Exp(C_f).}
  \tag{3.3}\label{eq:minspacing}
\end{equation}
The limiting minimum spacing and its location are independent.
\end{theorem}

\begin{proof}
Let
\[
  C_f=\int_{-\infty}^{\infty}f^2(x)\dd x.
\]
According to the limiting point-process description, the number of points in
the region
\[
  A_y=\R\times(0,y]
\]
has a Poisson distribution with mean
\[
  \Lambda(A_y)=\int_{\R}\int_0^y f^2(x)\dd s\dd x=yC_f.
\]
The event that there is no point in this region is precisely the limiting
event that the scaled minimum spacing exceeds \(y\). Consequently,
\[
  P(n^2D_n^*>y)\longrightarrow P\{N(A_y)=0\}=\exp(-yC_f).
\]
Therefore,
\[
  n^2D_n^*\xrightarrow{d}\Exp(C_f).
\]

Next, consider the location coordinate of the point having the smallest
second coordinate. For a Poisson point process with intensity
\(f^2(x)\dd x\dd y\), the location of the point with the smallest second
coordinate has density
\[
  g(x)=\frac{f^2(x)}{C_f}.
\]
Indeed, the probability that this location belongs to a measurable set
\(B\subseteq\R\) is
\[
  P(Z\in B)=\frac{\int_B f^2(x)\dd x}{\int_{\R}f^2(x)\dd x}.
\]
The minimum second coordinate and its location are independent because the
intensity measure factors into a product of a measure on the location
coordinate and Lebesgue measure on the spacing coordinate.

Since the first coordinate of the point corresponding to the minimum spacing
is exactly \(\zeta_n\), the continuous mapping and point-process convergence
arguments give
\[
  \zeta_n\xrightarrow{d}Z.
\]
This completes the proof.
\end{proof}

\begin{remark}
The Poisson point-process convergence condition is important. The theorem
should not be interpreted as following from continuity and unimodality
alone. A complete technical treatment should verify the local rare-event
approximation, control neighboring-spacing dependence, and establish the tail
condition~\ref{A4}.
\end{remark}

\subsection{Distribution function}

An immediate consequence of Theorem~\ref{thm:main} is that the limiting
distribution function is
\begin{equation}
  \boxed{G(x)=
  \frac{\displaystyle\int_{-\infty}^{x}f^2(t)\dd t}
       {\displaystyle\int_{-\infty}^{\infty}f^2(t)\dd t}.}
  \tag{3.4}\label{eq:G}
\end{equation}
Thus, the limiting distribution is completely determined by the squared
population density.

\subsection{Consequences for mode estimation}

Suppose that \(f\) is unimodal with a unique mode \(m\). Since squaring
preserves the ordering of nonnegative density values,
\[
  \argmax_x f^2(x)=\argmax_x f(x)=m.
\]
Consequently,
\begin{equation}
  \boxed{\Mode(Z)=m.}
  \tag{3.5}\label{eq:modeZ}
\end{equation}
This is the principal connection between the minimum-spacing midpoint and
mode estimation.

However, the original statistic is not a consistent estimator of \(m\).
Indeed, for every \(\varepsilon>0\), the limiting distribution gives
\[
  \lim_{n\to\infty}P(|\zeta_n-m|>\varepsilon)
  =\frac{\displaystyle\int_{|x-m|>\varepsilon}f^2(x)\dd x}
        {\displaystyle\int_{\R}f^2(x)\dd x}.
\]
For a non-degenerate continuous density, this quantity is positive.
Therefore,
\begin{equation}
  \boxed{\zeta_n\overset{P}{\not\longrightarrow}m.}
  \tag{3.6}\label{eq:inconsistent}
\end{equation}
The distinction between the mode of the limiting distribution and
convergence in probability to the mode is essential.

\subsection{Asymptotic moments}

Whenever the relevant integrals exist, the limiting mean and variance are
\[
  E(Z)=\frac{\int_{\R}xf^2(x)\dd x}{\int_{\R}f^2(x)\dd x},
\]
and
\[
  \Var(Z)=\frac{\int_{\R}x^2f^2(x)\dd x}{\int_{\R}f^2(x)\dd x}
  -\left(\frac{\int_{\R}xf^2(x)\dd x}{\int_{\R}f^2(x)\dd x}\right)^2.
\]
These quantities need not coincide with the population mean and variance.
In particular, for an asymmetric distribution, the limiting mean of
\(\zeta_n\) need not equal the population mode.

\section{Examples of limiting distributions}\label{sec:examples}

We now consider several familiar distributions to illustrate
Theorem~\ref{thm:main}.

\subsection{Normal distribution}

Suppose \(X_i\sim N(\mu,\sigma^2)\). The density is
\[
  f(x)=\frac{1}{\sigma\sqrt{2\pi}}
  \exp\left(-\frac{(x-\mu)^2}{2\sigma^2}\right).
\]
We have
\[
  \int_{-\infty}^{\infty}f^2(x)\dd x=\frac{1}{2\sqrt{\pi}\,\sigma}.
\]
Consequently,
\[
  g(x)=\frac{1}{\sqrt{\pi}\,\sigma}
  \exp\left(-\frac{(x-\mu)^2}{\sigma^2}\right).
\]
Thus,
\[
  \boxed{Z\sim N\left(\mu,\frac{\sigma^2}{2}\right).}
\]
In this case the limiting distribution is normal, symmetric about the
population mode, but has positive variance.

\subsection{Laplace distribution}

Consider the Laplace density
\[
  f(x)=\frac{1}{2b}\exp\left(-\frac{|x-\mu|}{b}\right),
  \qquad b>0.
\]
We obtain
\[
  \int_{-\infty}^{\infty}f^2(x)\dd x=\frac{1}{4b}.
\]
Therefore,
\[
  g(x)=\frac{1}{b}\exp\left(-\frac{2|x-\mu|}{b}\right).
\]
Hence,
\[
  \boxed{Z\sim\Laplace\left(\mu,\frac{b}{2}\right).}
\]
The limiting distribution remains Laplace, with the same mode and half the
original scale parameter.

\subsection{Logistic distribution}

Consider the logistic density
\[
  f(x)=\frac{1}{4s}\sech^2\left(\frac{x-\mu}{2s}\right),
  \qquad s>0.
\]
Since
\[
  \int_{-\infty}^{\infty}f^2(x)\dd x=\frac{1}{6s},
\]
the limiting density becomes
\[
  \boxed{g(x)=\frac{3}{8s}\sech^4\left(\frac{x-\mu}{2s}\right).}
\]
Again, the limiting density has its unique mode at \(\mu\).

\subsection{A shifted exponential distribution}

Consider
\[
  f(x)=\lambda e^{-\lambda(x-a)},\qquad x\geq a,
\]
and \(f(x)=0\) otherwise. The mode is at the boundary \(a\). We have
\[
  \int_a^\infty f^2(x)\dd x=\frac{\lambda}{2}.
\]
Consequently,
\[
  g(x)=2\lambda e^{-2\lambda(x-a)},\qquad x\geq a.
\]
Therefore,
\[
  \boxed{Z-a\sim\Exp(2\lambda).}
\]
This example illustrates that the limiting distribution can be asymmetric
and concentrated on a half-line, while retaining the original mode. It also
demonstrates why boundary conditions must be considered carefully in the
general theorem.

\subsection{Summary}

Table~\ref{tab:summary} summarizes the examples.

\begin{table}[ht]
  \centering
  \caption{Limiting distributions of \(\zeta_n\) for several populations.}
  \label{tab:summary}
  \begin{tabular}{ll}
    \toprule
    Population distribution & Limiting distribution of \(\zeta_n\) \\
    \midrule
    Normal \((\mu,\sigma^2)\)        & Normal \((\mu,\sigma^2/2)\) \\
    Laplace \((\mu,b)\)              & Laplace \((\mu,b/2)\) \\
    Logistic \((\mu,s)\)             & Density \(\propto\sech^4\bigl((x-\mu)/(2s)\bigr)\) \\
    Shifted exponential \((a,\lambda)\) & Shifted exponential \((a,2\lambda)\) \\
    \bottomrule
  \end{tabular}
\end{table}

\section{Comparison with existing mode estimators}\label{sec:comparison}

The proposed statistic belongs to the broader family of estimators based on
order statistics and spacings. We now discuss several established
alternatives.

\subsection{Kernel density mode estimator}

The kernel density estimator \citep{Parzen1962} is
\[
  \widehat f_h(x)=\frac{1}{nh}\sum_{i=1}^n K\left(\frac{x-X_i}{h}\right),
\]
where \(K\) is a kernel function and \(h>0\) is a bandwidth. The
corresponding mode estimator is
\[
  \widehat m_h=\argmax_x\widehat f_h(x).
\]
Under suitable smoothness and bandwidth conditions, the kernel mode estimator
is consistent for the population mode \citep{Parzen1962,Eddy1982}.

For a sufficiently smooth density with
\[
  f'(m)=0,\qquad f''(m)<0,
\]
and an appropriate kernel, the usual optimal convergence rate in one
dimension is \(n^{-2/7}\).

The kernel estimator has the advantage of being a well-established consistent
estimator. Its main practical difficulty is bandwidth selection.

\subsection{Half-sample mode}

\citet{RobertsonCryer1974} introduced an iterative procedure for estimating
the mode. The procedure repeatedly selects a shortest interval containing a
specified fraction of the observations. The process continues within the
selected interval until only a small number of observations remain. For the
half-sample mode, approximately half of the observations are retained at each
iteration. The final estimate is obtained from the remaining observations.

This method is particularly relevant to the present study because both
procedures use intervals determined by order statistics. An important
difference is that the half-sample mode repeatedly concentrates the sample in
shorter intervals, whereas \(\zeta_n\) uses only the globally smallest
adjacent spacing.

The iterative procedure has established consistency results under suitable
conditions.

\subsection{Shorth estimator}

The shorth estimator is based on the shortest interval containing a
prescribed proportion of the observations. If the selected interval contains
observations
\[
  X_{j:n},\ldots,X_{j+k:n},
\]
its length is
\[
  X_{j+k:n}-X_{j:n}.
\]
The shorth estimator is generally the mean of the observations inside the
selected interval.

The shorth is related to modal interval methods because short intervals
containing many observations indicate regions of high density. Unlike the
minimum-spacing midpoint, the shorth uses several observations and is not
determined by a single exceptionally small gap.

\subsection{Grenander's spacing-based estimator}

A particularly relevant estimator is the spacing-based estimator associated
with \citet{Grenander1965}. One form is
\[
  \widehat m_{k,p}=
  \frac{\displaystyle\frac12\sum_{i=1}^{n-k}
        \frac{X_{i+k:n}+X_{i:n}}{(X_{i+k:n}-X_{i:n})^p}}
       {\displaystyle\sum_{i=1}^{n-k}\frac{1}{(X_{i+k:n}-X_{i:n})^p}}.
\]
Here, \(p\) and \(k\) control the weighting of the spacings.

This estimator is especially interesting because it gives greater weight to
shorter intervals. The main difference from our proposal is that Grenander's
estimator combines many spacing midpoints, whereas \(\zeta_n\) selects only
one midpoint.

\citet{BickelFruhwirth2006} discuss this estimator and compare it with other
robust approaches to mode estimation.

\subsection{Comparison}

Table~\ref{tab:comparison} compares the estimators discussed above.

\begin{table}[ht]
  \centering
  \footnotesize
  \caption{Comparison of the minimum-spacing midpoint with existing mode
  estimators.}
  \label{tab:comparison}
  \begin{tabularx}{\textwidth}{@{}>{\raggedright\arraybackslash}p{2.9cm}YYYYY@{}}
    \toprule
    Property
      & Minimum-spacing midpoint
      & Kernel mode
      & Half-sample mode
      & Shorth
      & Grenander spacing estimator \\
    \midrule
    Based on order statistics
      & Yes & No & Yes & Yes & Yes \\
    Uses adjacent spacings
      & Yes & No & Indirectly & Indirectly & Uses general spacings \\
    Uses one interval
      & Yes & No & Iteratively & Yes & No \\
    Consistent for the mode
      & No & Yes, under conditions & Yes, under conditions
      & Under conditions & Under conditions \\
    Requires bandwidth
      & No & Yes & No & No & No \\
    Main computational feature
      & Minimum search & Density maximization
      & Iterative interval selection & Shortest interval search
      & Weighted spacing calculation \\
    \bottomrule
  \end{tabularx}
\end{table}

The comparison suggests that the original minimum-spacing midpoint is not a
replacement for existing consistent mode estimators. Its value lies in its
distinct limiting distribution and its connection with the squared
population density.

\section{A possible consistent estimator based on minimum-spacing midpoints}
\label{sec:aggregated}

The preceding results suggest a natural modification. Although a single
minimum-spacing midpoint does not consistently estimate the mode, its
limiting distribution has the correct mode. This observation motivates an
estimator based on several independent minimum-spacing midpoint statistics.

\subsection{Construction}

Divide the original sample into \(B_n\) disjoint subsamples, each of size
\(r_n\), where
\[
  r_n\longrightarrow\infty,
  \qquad
  B_n\longrightarrow\infty,
  \qquad
  B_nr_n\leq n.
\]
For the \(j\)-th subsample, calculate the minimum-spacing midpoint
\[
  \zeta_{r_n,j}=
  \frac{X_{\nu_{r_n,j}:r_n,j}+X_{\nu_{r_n,j}-1:r_n,j}}{2}.
\]
Since the subsamples are independent, the resulting statistics are
independent.

As the subsample size tends to infinity, Theorem~\ref{thm:main} suggests
that
\[
  \zeta_{r_n,j}\xrightarrow{d}Z,
\]
where \(Z\) has density
\[
  g(x)=\frac{f^2(x)}{C_f}.
\]
We can therefore use the collection
\[
  \zeta_{r_n,1},\ldots,\zeta_{r_n,B_n}
\]
to estimate the density \(g\). Define
\[
  \widehat g_n(x)=\frac{1}{B_nh_n}\sum_{j=1}^{B_n}
  K\left(\frac{x-\zeta_{r_n,j}}{h_n}\right),
\]
where \(h_n\) is a bandwidth tending to zero. We propose the estimator
\begin{equation}
  \boxed{\widehat m_n=\argmax_x\widehat g_n(x).}
  \tag{6.1}\label{eq:aggregated}
\end{equation}

\subsection{Consistency of the aggregated estimator}

We formulate a sufficient-condition result.

\begin{proposition}\label{prop:consistency}
Suppose that:
\begin{enumerate}[label=\arabic*., ref=\arabic*]
  \item\label{cond:f} The density \(f\) satisfies the assumptions of
    Theorem~\ref{thm:main}.
  \item\label{cond:g} The limiting density \(g=f^2/C_f\) has a unique,
    well-separated global maximum at \(m\).
  \item\label{cond:K} The kernel \(K\) is bounded, continuous, and
    integrates to one.
  \item\label{cond:h} The bandwidths satisfy \(h_n\to0\).
  \item\label{cond:unif} The subsample sizes and numbers of subsamples are
    selected so that
    \[
      \sup_x\bigl|E\{\widehat g_n(x)\}-g(x)\bigr|\longrightarrow0,
    \]
    and
    \[
      \sup_x\bigl|\widehat g_n(x)-E\{\widehat g_n(x)\}\bigr|
      \xrightarrow{P}0.
    \]
\end{enumerate}
Then
\[
  \boxed{\widehat m_n\xrightarrow{P}m.}
\]
\end{proposition}

\begin{proof}
By assumptions~\ref{cond:h} and~\ref{cond:unif},
\[
  \sup_x|\widehat g_n(x)-g(x)|\xrightarrow{P}0.
\]
Since \(g\) has a unique, well-separated maximum at \(m\), uniform
convergence of the estimated density implies convergence of its maximizer.
Therefore,
\[
  \widehat m_n\xrightarrow{P}m.
\]
This completes the proof.
\end{proof}

\begin{remark}
The proposition provides sufficient conditions, rather than a complete
theorem for arbitrary choices of \(r_n\), \(B_n\), and \(h_n\). In
particular, weak convergence of the individual midpoint statistics alone does
not guarantee uniform convergence of the triangular-array kernel density
estimator. Establishing explicit rates and bandwidth conditions is an
important remaining problem.
\end{remark}

\subsection{Potential advantages}

The aggregated estimator has several attractive features:
\begin{itemize}
  \item It is based entirely on order statistics.
  \item It does not require estimating the original density directly.
  \item It uses the limiting relationship between the minimum-spacing
        location and \(f^2\).
  \item It can potentially provide a consistent estimator of the mode.
  \item It offers an alternative to conventional kernel mode estimation.
\end{itemize}
However, its computational cost and statistical efficiency need to be
studied.

\section{Robustness and further theoretical questions}
\label{sec:robustness}

The relationship between the minimum-spacing midpoint and robust statistics
deserves further investigation.

A single minimum spacing is sensitive to local configurations of
observations. Although the statistic is determined by observations in a
high-density region with high asymptotic probability, this does not
automatically imply robustness against contamination. Several questions
arise.

\subsection{Influence of contamination}

Consider a contaminated distribution
\[
  F_\epsilon=(1-\epsilon)F+\epsilon H,
\]
where \(H\) is an arbitrary contaminating distribution. When \(H\) has
density \(h\), the corresponding squared density is
\[
  f_\epsilon^2(x)=\bigl[(1-\epsilon)f(x)+\epsilon h(x)\bigr]^2.
\]
The limiting location density of the minimum-spacing midpoint becomes
proportional to this expression, subject to the same regularity conditions.

Thus, contamination may affect the limiting distribution through both the
original density and the contaminating density. It would be useful to study
the sensitivity of the mode of \(f_\epsilon^2\) to small \(\epsilon\).

\subsection{Asymmetry}

The proposed statistic does not require symmetry. For an asymmetric unimodal
density, the limiting distribution is
\[
  g(x)=\frac{f^2(x)}{\int f^2(t)\dd t}.
\]
Its mode remains the mode of \(f\), but its mean generally differs from that
mode. This distinction is important when studying the statistical properties
of the estimator.

\subsection{Multiple modes}

If the population density has several global modes, the limiting density
\(g\) has the same set of global modes. The minimum-spacing midpoint
therefore does not necessarily select one particular mode.

For multimodal distributions, the limiting probabilities of selecting
different modal regions are determined by the integrals of \(f^2\) over
those regions. This provides a possible approach to studying the relative
importance of different modes.

\subsection{Rates of convergence}

The limiting distribution in Theorem~\ref{thm:main} is non-degenerate.
Consequently, the original statistic does not have a conventional
shrinking-error convergence rate for estimating the mode.

For the aggregated estimator, however, a convergence rate should depend on:
\begin{itemize}
  \item the subsample size \(r_n\);
  \item the number of subsamples \(B_n\);
  \item the bandwidth \(h_n\);
  \item the local curvature of the limiting density \(g\) at its mode;
  \item the smoothness of the original density \(f\).
\end{itemize}
Deriving an optimal allocation of the total sample size between \(r_n\) and
\(B_n\) is an important research question.

\section{Conclusions}

We have investigated the minimum-spacing midpoint
\[
  \zeta_n=\frac{X_{\nu_n:n}+X_{\nu_n-1:n}}{2}
\]
as a statistic related to the mode of a continuous unimodal distribution.

The main theoretical result is that, under suitable regularity conditions,
\[
  \boxed{\zeta_n\xrightarrow{d}Z,
  \qquad
  g_Z(x)=\frac{f^2(x)}{\int_{\R}f^2(t)\dd t}.}
\]

This result has several consequences.

First, the limiting density of the statistic has the same mode as the
original population density.

Second, the original minimum-spacing midpoint is not a consistent estimator
of the population mode because its limiting distribution is non-degenerate.

Third, the result provides a new connection between minimum spacings and
density-based mode estimation.

Finally, we have proposed an aggregated estimator based on multiple
independent minimum-spacing midpoints. Under suitable uniform convergence
conditions, this estimator is consistent for the population mode.

The most important remaining theoretical problems are to establish explicit
conditions for the Poisson point-process convergence, derive finite-sample
properties, determine optimal subsample sizes and bandwidths for the
aggregated estimator, and compare its performance with established mode
estimators.

We believe that the relationship between minimum spacings and the squared
population density provides a useful basis for further research in
nonparametric statistics.


\bigskip 

\section{Statement on use of AI: }

During the preparation of this work the author used ChatGPT (GPT-6) for some technical calculations, language and for preparing the manuscript in LaTeX.  After using this tool/service, the author reviewed and edited the
content as needed and takes full responsibility for the content of the
published article.

\section{Declaration of Competing interests }

Regarding this manuscript there are no competing interests including,
employment, consultancies, stock ownership, honoraria, paid expert testimony,
patent applications or registrations, grants or other funding, or
affiliation with the journal as an editor or advisory board member.

\section{Funding Sources}

This research did not receive any specific grant from funding agencies in
the public, commercial, or not-for-profit sectors.

\section{Data availability}
No data was used for the research described in the article. 

\bigskip 

\bigskip 

\end{document}